\documentclass[11pt,a4paper]{article}
\usepackage[margin=25mm,top=25mm,bottom=26mm,headheight=15pt]{geometry}
\usepackage{amsmath,amsthm,amssymb}
\usepackage{xcolor,fancyhdr}
\usepackage[bookmarksnumbered=true]{hyperref}
\definecolor{navy}{HTML}{193D58}
\definecolor{link}{HTML}{11655F}
\hypersetup{pdfauthor={Jiang Yang, Xin Zhang},colorlinks=true,citecolor=link,linkcolor=navy,urlcolor=link}
\newtheorem{theorem}{Theorem}[section]
\newtheorem{lemma}[theorem]{Lemma}
\newtheorem{corollary}[theorem]{Corollary}
\newtheorem{proposition}[theorem]{Proposition}
\theoremstyle{definition}
\newtheorem{remark}[theorem]{Remark}
\newcommand{\doi}[1]{\href{https://doi.org/#1}{\texttt{#1}}}
\newcommand{\cardc}{\mathfrak c}
\newcommand{\NN}{\mathbb N}
\newcommand{\ZZ}{\mathbb Z}
\newcommand{\FF}{\mathbb F}
\newcommand{\disc}{\mathrm{disc}}

\newcommand{\papername}[1]{\thispagestyle{plain}\begin{center}
  {\LARGE\bfseries\color{navy}#1\par}\end{center}\vspace{.4em}}
\newcommand{\keywords}[1]{\par\smallskip\noindent\textit{Keywords.} #1\par}
\author{}
\date{}
\newcommand{\HH}{\mathcal H}
\newcommand{\LL}{\mathcal L}
\newcommand{\GL}{\operatorname{GL}}
\newcommand{\Down}{\operatorname{Down}}

\newcommand{\shortheading}{Finite orders of Hausdorff group topologies}
\newcommand{\Zar}{\mathfrak Z}
\newcommand{\Mar}{\mathfrak M}
\hypersetup{pdftitle={Finite distributive lattices as orders of Hausdorff group topologies}}
\begin{document}
\papername{Finite distributive lattices as orders of\\[3pt] Hausdorff group topologies}
\begin{center}
Jiang Yang\textsuperscript{a}, Xin Zhang\textsuperscript{a,*}\\[4pt]
{\small\itshape\textsuperscript{a}School of Mathematical Sciences,
Guangxi Minzu University, Nanning 530006, P.R. China\par}
\end{center}
\begingroup
\renewcommand{\thefootnote}{\fnsymbol{footnote}}
\footnotetext[1]{Corresponding author.\newline
\textit{Email addresses:} \texttt{yangjiangdy@126.com} (Jiang Yang),
\texttt{15247161004@163.com} (Xin Zhang)}
\endgroup
\begin{abstract}
Every finite distributive lattice occurs as the full inclusion order of the Hausdorff group topologies on a group of cardinality continuum. We exhibit an identity neighborhood base for each topology and recover its parameter from the discrete summands of a fixed Boolean subgroup. The least topology is both the Zariski topology and the Markov topology. In particular an infinite group can admit just one nondiscrete Hausdorff group topology, giving a negative answer to Arnautov's Question 14.5(a) in the Kourovka Notebook. In a separate result we show that the interval above the pro-$3$ topology of any nonabelian free group contains a copy of every finite lattice as a sublattice.
\end{abstract}

\section{Introduction}
For a group $G$ let $\HH(G)$ denote the set of all Hausdorff group topologies on $G$, ordered by inclusion. A group admitting a nondiscrete member of $\HH(G)$ is called topologizable. Such a group has at least two comparable topologies. How long a chain of successive covers must there be? The following problem places no restriction on cardinality.

\smallskip
\noindent\textbf{Question \cite[14.5(a), p.~74]{KN} (V.~I. Arnautov).}
\emph{If $G$ is an infinite topologizable group, does $\HH(G)$ contain a non-refinable chain of length $k$ for every positive integer $k$?}

\smallskip
Here length counts strict steps in $\tau_0<\cdots<\tau_k$ and non-refinability excludes an intermediate group topology at any step. Any topology finer than a Hausdorff topology is Hausdorff, so it makes no difference whether one checks a step in the full lattice of group topologies or just in $\HH(G)$.

The question appears in the fourteenth issue of the \emph{Kourovka Notebook} (1999). The entry records an affirmative answer for countable nilpotent groups, attributed there to A.~G. Topale. A related result of Arnautov \cite{A10} bounds the lengths of chains between given endpoints in a nilpotent group when a finite non-refinable chain between those endpoints is known. Peng \cite{Peng} settled the different question 14.5(d) about chains in infinite abelian groups. Part (a) covers arbitrary infinite topologizable groups.

Write $\cardc=2^{\aleph_0}$. For countable groups there is a further constraint. Dikranjan and Protasov \cite{DP} showed that a countable topologizable group has $2^{\cardc}$ maximal nondiscrete Hausdorff group topologies. See also the refinement results of Arnautov and Ermakova \cite[Theorem 3.1]{AE} starting from a nondiscrete first-countable Hausdorff group topology on a countable group. The number of maximal elements below the discrete topology does not by itself prescribe the lengths of non-refinable chains. It does show that a group with $1<|\HH(G)|<\aleph_0$ must be uncountable.

For a partially ordered set $J$ write $\Down(J)$ for the lower sets of $J$ ordered by inclusion. A lower set contains every element below each of its members.
\begin{theorem}\label{real}
For each finite partially ordered set $J$ there is a group $G$ of cardinality $\cardc$ such that
\[
   \HH(G)\cong\Down(J).
\]
The least member of $\HH(G)$ is both the Zariski and the Markov topology of $G$. For each $I\in\Down(J)$ formula \eqref{basis} gives a neighborhood base for the corresponding topology. In particular every finite distributive lattice is realizable as the entire order $\HH(G)$.
\end{theorem}

\begin{corollary}\label{answer}
For every positive integer $m$ there is an infinite group with precisely $m$ nondiscrete Hausdorff group topologies, all comparable. Question 14.5(a) has a negative answer.
\end{corollary}
\begin{proof}
Take $J$ to be a chain of $m$ elements. There are $m+1$ lower sets, and the largest one corresponds to the discrete topology. No strictly increasing chain has length $m+1$. In particular $m=1$ excludes length two. Taking $m=2$ gives two distinct nondiscrete topologies and excludes length three.
\end{proof}

\subsection*{Method and background}
Markov \cite{Markov} asked whether there exists an infinite group with no nondiscrete Hausdorff group topology. Shelah \cite{Shel} constructed an uncountable example under the continuum hypothesis. Olshanskii \cite{Olsh} gave a countable example in ZFC. For an account of the role of equations see \cite[Sections 1--2]{KOO}. Our construction needs a group with one equation whose set of nonsolutions is a singleton, together with two parameters having trivial common centralizer. We use the theorem of Klyachko, Olshanskii and Osin \cite[Theorem 2.3]{KOO}, which builds on Obraztsov's embedding theorem \cite{Obr}. A compactness argument with order indiscernibles, in the tradition of Ehrenfeucht and Mostowski \cite{EM}, then produces the required action on a non-topologizable normal subgroup.

The purpose of that subgroup is to force a prescribed subgroup $V$ to be open. This reduces the classification on the larger group to that of invariant topologies on $V$. We use finite sums of countable Boolean groups. A relevant result on modules over the endomorphism ring was stated by Ursul and Tripe \cite[Example 3]{UT}. The passage from invariant topologies to module topologies is also explained by the classical sum theorem of Zelinsky \cite{Zel}, since the vector spaces in question are infinite-dimensional. We give a direct proof using shears in Section~\ref{blocks}. The partial order on the summands is encoded by elementary shears.

Two other order questions illustrate the difference between prescribing an entire order and embedding lattices into an interval. Section~\ref{freeSec} gives a single Hausdorff interval on each nonabelian free group that contains every finite lattice. The final application records a consequence of a coprime product construction for the recovery of an abelian group from its topology orders.

\section{Preliminaries}\label{extension}
\subsection{Groups and actions}
We use multiplicative notation with identity $1$, except on abelian groups written additively with identity $0$. Write $C_n$ for a cyclic group of order $n$, $S_n$ for a symmetric group on $n$ letters and $\langle A\rangle$ for the subgroup generated by $A$. The exponent of a group of finite exponent is the least positive $m$ with $g^m=1$ for all $g$. We use $[g,s]=gsg^{-1}s^{-1}$ and $C_G(s)=\{g\in G:[g,s]=1\}$. A simple group is a nontrivial group with no proper nontrivial normal subgroup. A group is nilpotent if the series $G_1=G$, $G_{n+1}=\langle[g,h]:g\in G,\ h\in G_n\rangle$ eventually reaches $1$. A group is left-orderable if some linear order on it is preserved by every left translation. An action of $P$ by automorphisms on $N$ defines $N\rtimes P$ by
\[
            (x,p)(y,q)=(x(p\cdot y),pq).
\]
An action need not be faithful. A free group on a set of generators admits a unique homomorphism extending any assignment of the generators to elements of another group. Its rank is the cardinality of the free generating set.

\subsection{Group topologies}
A group topology makes multiplication and inversion continuous. We allow non-Hausdorff group topologies in $\LL(G)$, the full lattice of such topologies. Write $\disc$ for the discrete topology. The order is inclusion of open sets, so $\sigma\le\tau$ means that each $\sigma$-neighborhood of $1$ contains a $\tau$-neighborhood of $1$. A neighborhood may contain an open neighborhood without itself being open. Translations and conjugations are homeomorphisms. First countability amounts to a countable neighborhood base at the identity. A nonempty downward directed family of subgroups is an identity base for a group topology if each conjugate of a base member contains a base member. Indeed the subgroup condition ensures the product and inverse conditions at $1$, and conjugation transports them to arbitrary points. The topology is Hausdorff precisely when the intersection of the base is trivial.

A topology on a group with a $P$-action is $P$-invariant if each fixed $p$ acts by a homeomorphism. We write $\HH(V)^P$ for the invariant Hausdorff group topologies on $V$. A topological group is precompact if each identity neighborhood has finitely many left translates covering the group. The corresponding order of Hausdorff precompact group topologies is denoted by $\mathcal P(G)$. A character here means an algebraic homomorphism of an abelian group into the circle group. Its continuity is specified when needed. The Bohr topology is the coarsest topology making all these characters continuous.

For a group $B$, the Zariski topology $\Zar_B$ has as a subbase the sets
$\{x\in B:w(x)\ne 1\}$, where $w$ is any group word in one variable with coefficients in $B$. The Markov topology $\Mar_B$ is the intersection of all members of $\HH(B)$, taken as families of open sets. Thus
\[
          \Zar_B\subseteq\Mar_B\subseteq\tau
          \qquad(\tau\in\HH(B)).
\]
Indeed, equations have closed solution sets in every such $\tau$. Left and right translations preserve $\Zar_B$ by substitution into words. We do not assume that $\Zar_B$ is a group topology. For comparison, Banakh, Guran and Protasov \cite{BGP} identified the Zariski and Markov topologies with pointwise convergence for permutation groups containing all finitely supported permutations of an infinite set. Elliott \cite{Ell} proved that the Zariski topology on Thompson's groups $F$ and $T$ agrees with the respective compact-open topology, whereas on Thompson's group $V$ it fails to be Hausdorff. Thus one must verify the group topology assertion for the group at hand.

\subsection{Partial orders and lattices}
A cover $\sigma\prec\tau$ is a strict inequality with no intermediate element. A chain of length $k$ is non-refinable if all $k$ steps are covers. In $\LL(G)$ the join $\bigvee_i\tau_i$ is the topology induced by the diagonal into the product of the $(G,\tau_i)$, and the meet $\bigwedge_i\tau_i$ is the join of all common lower bounds. An interval with Hausdorff lower endpoint is a lattice with the same binary operations. This use of intervals requires no least element of $\HH(G)$.

A distributive lattice satisfies the distributive laws for $\wedge,\vee$. In a modular lattice $x\le z$ implies $x\vee(y\wedge z)=(x\vee y)\wedge z$. A nonzero element of a finite lattice is join-irreducible if it cannot be written as a join of two strictly smaller elements. In $\Down(J)$, the lower sets of a poset $J$, meets and joins are intersections and unions. We use the finite representation theorem of Birkhoff \cite{Bir} and recall its proof below.

\subsection{Linear algebra and finite characters}
The field of $p$ elements is denoted by $\FF_p$ for prime $p$. Direct sums consist of families of finite support, and $\GL(W)$ denotes the invertible linear maps on $W$. On an abelian group, endomorphisms form a ring under addition and composition. For the discrete endomorphism ring, continuity of the module action is equivalent to continuity of each endomorphism separately. A Boolean group is a vector space over $\FF_2$ under addition. The codimension of $H\le W$ is $\dim(W/H)$. A shear from one summand to another adds a linear image of the first coordinate to the second and fixes all other coordinates. On a finite Boolean group $E$, write $\mathbb E_x$ for the uniform average over $E$. For a character $\chi$ and real functions $f,g$ on $E$, use
\[
 \widehat f(\chi)=\mathbb E_x f(x)\chi(x),\qquad
 (f*g)(x)=\mathbb E_y f(y)g(x-y).
\]
Here each character has values in $\{1,-1\}$. We write $1_A$ for the indicator of $A$ and $rA$ for its $r$-fold sumset when $r$ is a positive integer.

\subsection{Ramsey's theorem and logical compactness}
In the infinite Ramsey theorem \cite{Ram}, every finite coloring of the $r$-element subsets of a countably infinite set, for fixed $r\ge1$, is constant on all $r$-element subsets of some infinite subset. The compactness theorem of first-order logic states that a set of sentences has a model if each finite subset does. We use constants for specified group elements and for an ordered family. Only equations between words with named coefficients will be required to have the same truth value on increasing tuples of the same length.

\section{Realizing the full order of Hausdorff group topologies}\label{blocks}
\subsection{An open subgroup forced by equations}

\begin{lemma}\label{lock}
Let $P$ be an infinite left-orderable group acting by automorphisms on an abelian group $V$. There exists a group $G$ containing $V$ with $|G|=\max(|P|,|V|)$ for which $V$ is $\Zar_G$-open and restriction gives an order isomorphism
\[
              \HH(G)\ \longrightarrow\ \HH(V)^P .
\]
The action of $P$ on $V$ is realized by conjugation in $G$.
\end{lemma}
\begin{proof}
\emph{The initial group.}
By \cite[Theorem 2.3(a),(b),(d),(e)]{KOO}, applied with a sufficiently large parameter $n_0$ coprime to $6$ and countably many copies of the cyclic group of order three, there is an infinite simple two-generated group $K_0$ with an equation in one unknown having exactly one nonsolution. For the two generators take nonidentity elements in two of the distinct displayed maximal subgroups, using parts (a), (b) and (d). If $d$ is the unique nonsolution of $w_0(z)=1$, use $w_0(dz)=1$, whose unique nonsolution is $1$. Name all coefficients of the equation and two generators $a,b$ in a finite tuple $\mathbf a$. Since the group is centerless we have, for a word $w$,
\begin{equation}\label{eq-w}
 \forall z\ \big(w(z,\mathbf a)=1\ \Longleftrightarrow\ z\ne1\big),\qquad
 \forall z\ \big([z,a]=[z,b]=1\ \Longrightarrow\ z=1\big).
\end{equation}

\emph{An action fixing the parameters.}
Fix a left-invariant linear order on $P$. Use a constant symbol for each component of $\mathbf a$. Introduce constants $x_p$ for $p\in P$. In addition to the group axioms and \eqref{eq-w}, require $x_p\ne x_q$ whenever $p\ne q$, and require for every group word $v$ and all increasing tuples of equal finite length that
\begin{equation}\label{eq-types}
 v(x_{p_1},\ldots,x_{p_r},\mathbf a)=1
 \quad\Longleftrightarrow\quad
 v(x_{q_1},\ldots,x_{q_r},\mathbf a)=1.
\end{equation}
Every finite set of these requirements holds in $K_0$ with suitable choices of the finitely many constants involved. Enumerate a countably infinite set of distinct elements. Color increasing $r$-tuples by the truth values of the finitely many relevant equations of arity $r$. Repeated applications of the infinite Ramsey theorem, once per positive arity, give an infinite homogeneous sequence. Constraints with no $x_p$ are unchanged. Assign the named indices in increasing order from this sequence.

First-order compactness gives a model. Take its subgroup $K$ generated by $\mathbf a$ and the $x_p$. The universal sentences \eqref{eq-w} persist on restriction to this subgroup. Neither simplicity nor generation by $a,b$ is required of $K$. By \eqref{eq-types} each translation $p\mapsto hp$ induces an automorphism of $K$ fixing $\mathbf a$. Indeed any relation involves a finite ordered list of distinct indices, with repetitions recorded in the word. Its translate is again a relation, and $h^{-1}$ gives the inverse. The automorphisms form a $P$-action. This action on $K$ is faithful because $h\cdot x_{1_P}=x_h$, even when the original action on $V$ has a nontrivial kernel. The distinct elements $x_p$ give $|K|\ge |P|$, and finite words over an infinite alphabet of size $|P|$ give the reverse bound. In any Hausdorff group topology on $K$ the equation in \eqref{eq-w} has a closed solution set, so $\{1\}$ is open.

\emph{Three open centralizers.}
Form $G=(V\times K)\rtimes P$ with the two prescribed actions. Its underlying set has cardinality $\max(|P|,|V|)$. Both $K$ and $V$ are normal in $G$. For $s\in K$ put $[g,s]=gsg^{-1}s^{-1}$. This belongs to $K$ for every $g\in G$, so \eqref{eq-w} yields
\[
    C_G(s)=\{g\in G:w([g,s],\mathbf a)\ne1\}.
\]
Thus each such centralizer is $\Zar_G$-open. In particular these centralizers are open in every Hausdorff group topology. One can also see the latter fact from continuity of the commutator map into the discrete subspace $K$. For $g=(v,k,p)$, conjugation sends $s\in K$ to $k(p\cdot s)k^{-1}$. Since $P$ fixes $a,b$, centralizing both is equivalent to $k=1$. With $k=1$, centralizing $x_{1_P}$ requires $x_p=x_{1_P}$, hence $p=1_P$. We have proved
\[
       C_G(a)\cap C_G(b)\cap C_G(x_{1_P})=V .
\]
In particular $V$ is open in every Hausdorff group topology on $G$.

\emph{Restriction and extension.}
Let $\tau\in\HH(G)$ be arbitrary. Restriction gives $\sigma=\tau|_V\in\HH(V)^P$ by conjugation. For any $O\subseteq G$,
\begin{equation}\label{coset}
 O\in\tau\quad\Longleftrightarrow\quad
      (g^{-1}O)\cap V\in\sigma\quad\text{for all }g\in G .
\end{equation}
The forward implication uses translations. Conversely each open trace is open in $G$ since $V$ is open, and translating these traces back and taking their union gives $O$. In particular no further choice of topology on the coset space or of relations between open sets on different cosets remains.

Conversely, for arbitrary $\sigma\in\HH(V)^P$, give $V$ the topology $\sigma$, equip $K\rtimes P$ with the discrete topology, and use the product topology in
$G=V\rtimes(K\rtimes P)$. The action is continuous since the acting group is discrete and each of its elements acts by a homeomorphism. The formulas for multiplication and inversion now give a Hausdorff group topology. The resulting topology restricts to $\sigma$ on $V$ and satisfies \eqref{coset}. This proves surjectivity. Formula \eqref{coset} proves injectivity and order reflection, and restriction preserves inclusion.
\end{proof}

\begin{remark}
Every Hausdorff group topology on $G$ in Lemma~\ref{lock} has an infinite discrete quotient $G/V$. In particular none is precompact, even if its restriction to $V$ is precompact.
\end{remark}

\subsection{The two possible topologies on one summand}
Put $W=\FF_2^{(\NN)}$, where $\NN=\{1,2,\ldots\}$. Let $\beta$ have the finite-codimensional subspaces as a base at zero. It is Hausdorff since linear functionals separate vectors, and nondiscrete since $W$ has infinite dimension.

This is the Bohr topology. Indeed, each character of $W$ is of the form $v\mapsto(-1)^{\lambda(v)}$ for a linear functional $\lambda$, so the initial topology of all characters is $\beta$. For the character description of precompact abelian groups see Comfort and Ross \cite{CR}.

Ursul and Tripe \cite[Example 3(v),(viii), pp.~68--69]{UT} state that the Bohr topology is least among Hausdorff module topologies over the discrete endomorphism ring and maximal among the nondiscrete ones. In their proof of (viii) an open subgroup for a strict refinement is chosen that is not Bohr open. The existence of such a subgroup requires justification for a general group topology. We start from arbitrary identity neighborhoods and derive the required subgroups in the precompact case. In the other case we obtain discreteness directly.
\begin{lemma}\label{block}
The only Hausdorff group topologies on $W$ invariant under $\GL(W)$ are $\beta$ and the discrete topology.
\end{lemma}
\begin{proof}
\emph{All endomorphisms are continuous.} Write $W=A\oplus B$ with both summands countably infinite-dimensional. Every linear map from one summand to the other, extended by zero on the latter, is continuous. Its square is zero, so it is the difference between an invertible shear and the identity. Explicitly, if $T^2=0$ then $(1+T)^{-1}=1-T$ and $T=(1+T)-1$. Each diagonal block map is a composition of two such off-diagonal maps, using an isomorphism of the two spaces. Thus all endomorphisms are continuous. A linear functional composed with the inclusion of a line is one such endomorphism. The line in its induced Hausdorff topology is discrete. It follows that the given topology contains $\beta$.

\emph{The nonprecompact case.} If a zero neighborhood $U$ has no finite family of translates covering $W$, inductively choose
\[
            v_n\notin \operatorname{span}(v_0,\dots,v_{n-1})+U.
\]
The previous span is finite, with the empty span equal to $\{0\}$. Let $e_1,e_2,\ldots$ be the standard basis. The endomorphism $T(e_{n+1})=v_n$ for $n\ge0$ has $T^{-1}(U)=\{0\}$. Indeed if a nonzero finite sum with last index $n+1$ maps into $U$, its image has the form $v_n+w$ with $w$ in the earlier span, contrary to the choice of $v_n$. Continuity implies discreteness.

\emph{The precompact case.} Otherwise every neighborhood has finitely many translates covering $W$. We apply the finite Fourier argument of Bogolyubov on each finite-dimensional section, as in \cite[Proposition 1.3]{Wolf}. The bound on codimension must be independent of the dimension of the section to pass to $W$. Fix a zero neighborhood $O$. Choose $U$ with $4U=U+U+U+U\subset O$ and $W=F+U$, $|F|=m<\infty$. In each sufficiently large initial coordinate space $E_n$ containing $F$, the set $A_n=E_n\cap U$ has density $\alpha\ge 1/m$. Indeed $E_n=F+(E_n\cap U)$ once $F\subseteq E_n$. Use the normalized Fourier transform of Section~\ref{extension} with $f=1_{A_n}$. The characters form an orthonormal basis by cancellation in pairs for nontrivial characters and the count $|E_n|$ of characters. Thus $\sum_\chi\widehat f(\chi)^2=\alpha$. At most $2/\alpha^2$ characters have $\widehat f(\chi)^2\ge\alpha^3/2$. On their common kernel $H_n$, the normalized fourfold convolution satisfies
\[
 f^{*4}(x)=\sum_\chi\widehat f(\chi)^4\chi(x)
 \ \ge\ \alpha^4-(\alpha^3/2)\alpha>0 .
\]
Here $f^{*4}=f*f*f*f$. Substitution of $x=y+z$ gives $\widehat{f*g}=\widehat f\,\widehat g$, which proves the equality by Fourier inversion on this orthonormal basis. The trivial character contributes $\alpha^4$, and the bound on the other terms uses Parseval on the omitted characters. Hence $H_n\subset 4A_n\subset O$ and $\operatorname{codim}_{E_n}H_n\le2m^2$.

On each fixed $E_j$ there are finitely many possibilities for $H_n\cap E_j$. Thin to nested infinite index sets, stabilizing one more intersection at each stage. Taking increasing indices along the diagonal gives eventual constancy at every fixed $j$. The stabilized subspaces are compatible and their union $H$ lies in $O$. Its codimension is at most $2m^2$, since any larger finite linearly independent family modulo $H$ would already occur in one $E_j$. Thus the topology is contained in $\beta$.
\end{proof}

\subsection{Classification by lower sets}
\begin{proof}[Proof of Theorem~\ref{real}]
\emph{The acting group.}
For each $i\in J$ take a copy $W_i$ of $W$ and let $V=\bigoplus_{i\in J}W_i$. Let $\Gamma$ be generated by independent block automorphisms and the shears adding $T(v_i)$ to $v_j$ for every $i<j$ in $J$ and all linear $T:W_i\to W_j$. As $V$ is at most countable, $|\Gamma|\le\cardc$. Let $P$ be free of rank $\cardc$ and map a generating set onto $\Gamma$. This gives an epimorphism $P\to\Gamma$.

Such a free group is left-orderable. Well-order its generators and use the substitutions $g_i\mapsto 1+X_i$ in noncommuting formal power series over $\ZZ$, with inverses given by geometric series. In a nonempty reduced syllable word $g_{i_1}^{a_1}\cdots g_{i_r}^{a_r}$ with successive indices distinct, the coefficient of $X_{i_1}\cdots X_{i_r}$ is $\prod a_j\ne0$. The monomial has $r$ successive runs of distinct adjacent variables, so all $r$ syllables must contribute exactly one variable each. The substitution is injective. At each degree a series obtained from a group word involves only finitely many monomials. This is the Magnus expansion. Compare the coefficients of two series at their first differing monomial, ordered by degree and then lexicographically. Left multiplication by a series with constant coefficient $1$ preserves that comparison.

\emph{No other topologies occur.}
In a $\Gamma$-invariant Hausdorff group topology on $V$, the projection onto each $W_i$ is continuous. Indeed split $W_i=A_i\oplus B_i$ as in Lemma~\ref{block}, and extend an isomorphism $A_i\to B_i$ and its inverse by zero on the complementary summands of $V$. These two maps are differences of internal shears and the identity. Their composites in the two orders are the projections onto $A_i$ and $B_i$, and the sum is the projection onto $W_i$. The coordinate map to the product of the induced spaces is continuous. Its inverse is continuous by finite addition. Thus the topology is exactly the product of its restrictions. Lemma~\ref{block} applies to each one.

Let $I$ be the set of indices with discrete topology. If $i<j$ and $j\in I$, take a shear from $W_i$ to $W_j$ with $T$ an isomorphism. Subtracting the identity and restricting to $W_i$ shows that $T$ is continuous into a discrete space. Its kernel is zero, so $i\in I$. Conversely every lower set $I$ defines an invariant product by using the discrete topology on $I$ and $\beta$ elsewhere. To check the shears, every map out of a discrete block is continuous, and between two $\beta$ blocks inverse images of finite-codimensional subspaces have finite codimension. A shear from a nondiscrete block to a discrete one is excluded by the lower-set condition. The same checks apply to the inverse shears.

The epimorphism $P\to\Gamma$ gives $\HH(V)^P=\HH(V)^\Gamma$, since the two actions have the same image in $\GL(V)$. Lemma~\ref{lock} now applies to this $P$ and $V$. The order corresponds exactly to inclusion of the discrete index sets, since $\beta$ is strictly below the discrete topology on every block. When $J$ is empty, $V=0$ and the only Hausdorff group topology on $G$ is discrete. In all cases $|G|=\cardc$.

\emph{An explicit list.} For a lower set $I$ denote the extended topology by $\tau_I$. Put $W_j^*=\operatorname{Hom}_{\FF_2}(W_j,\FF_2)$. For each $j\notin I$ let $F_j$ range over the finite subsets of $W_j^*$, independently, and write $\mathbf F=(F_j)_{j\notin I}$. The preceding arguments give precisely the following identity bases in $G$.
\begin{equation}\label{basis}
 U(I,\mathbf F)=\left\{v\in V:
 \begin{array}{ll}
 v_i=0 & (i\in I),\\
 \lambda(v_j)=0 & (j\notin I,\ \lambda\in F_j)
 \end{array}\right\}.
\end{equation}
Indeed the finite-codimensional subspaces of each $W_j$ are exactly intersections of finitely many kernels, by choosing a basis of the dual of the quotient. There are only finitely many summands, so these independent block conditions form a base on $V$. Formula \eqref{coset} transfers that base to $G$. Thus $O\subseteq G$ is $\tau_I$-open exactly when for each $g\in O$ there exists a tuple $\mathbf F$ with $gU(I,\mathbf F)\subseteq O$. One recovers the parameter by
\[
 I=\{i\in J:\{0\}\text{ is open in }(W_i,\tau_I|_{W_i})\}.
\]
If $i\notin I$ every set in \eqref{basis} contains a nonzero vector of $W_i$. If $I=J$ the base is $\{\{0\}\}$, giving the discrete topology. In particular there is no assumption of first countability, of linearity of an unknown topology, or of a prescribed topology on $G/V$.

\emph{Equations for the least topology.}
Let $\tau_*$ correspond to $I=\varnothing$. The subgroup $V$ is $\Zar_G$-open by Lemma~\ref{lock}. Fix a nonzero functional $\lambda:W_i\to\FF_2$ and choose $0\ne u\in\ker\lambda$. The map $v_i\mapsto v_i+\lambda(v_i)u$ is an involutive linear automorphism. Choose $p\in P$ inducing it on $W_i$ and acting trivially on every other block. Identifying $u$ with its image in $G$ gives
\[
       \{v\in V:\lambda(v_i)=0\}
        = V\cap\{g\in G:pgp^{-1}g^{-1}\ne u\}.
\]
Indeed the commutator on $V$ equals $\lambda(v_i)u$ in additive notation. Finite intersections of these sets give a base at the identity for $\tau_*$, because a finite-codimensional subspace is an intersection of finitely many kernels. Translations are $\Zar_G$-homeomorphisms, so $\tau_*\subseteq\Zar_G$. For $V=0$ the same inclusion follows directly from openness of $V$. Hence
\[
                  \tau_*=\Zar_G=\Mar_G .
\]

Finally in a finite distributive lattice every element is a join of the nonzero join-irreducibles below it, by induction. Each such irreducible $p$ is join-prime. Indeed $p\le x\vee y$ gives $p=(p\wedge x)\vee(p\wedge y)$, so $p\le x$ or $p\le y$. Sending each element to the lower set of these irreducibles below it is therefore an isomorphism, with inverse given by join, including the empty join.
\end{proof}

\begin{corollary}\label{chains}
For $I\subseteq I'$ in $\Down(J)$ every non-refinable chain from $\tau_I$ to $\tau_{I'}$ has length $|I'\setminus I|$. The possible positive lengths in $\HH(G)$ are precisely $1,\ldots,|J|$.
\end{corollary}
\begin{proof}
For a proper inclusion, adjoining one minimal element of $I'\setminus I$ to $I$ gives a lower set between $I$ and $I'$, possibly equal to $I'$. Thus covers add exactly one element. By successively adjoining minimal remaining elements from $\varnothing$ to $J$ one obtains a chain whose initial segments realize all the asserted lengths. For $J=\varnothing$ there are no positive lengths.
\end{proof}

\begin{remark}
When $J$ consists of two distinct comparable indices the three possible pairs of block topologies are
$(\beta,\beta)$, $(\disc,\beta)$ and $(\disc,\disc)$ in increasing index order. When $J$ consists of two incomparable indices the fourth pair $(\beta,\disc)$ is also available. This is the effect of precisely one direction of shear.
\end{remark}

\section{Sublattices and reconstruction}\label{freeSec}
\subsection{A universal interval for a free group}
Problem 520 in \emph{Open Problems in Topology} is a question brought to the attention of Comfort \cite[Question 3I.2, p.~335]{Comfort} by D.~B. Shakhmatov. Are $\HH(F(\kappa))$ and $\HH(FA(\kappa))$ nonisomorphic for every infinite $\kappa$, where the groups are free and free abelian on $\kappa$ generators? Arnautov and Topal\u a \cite{AT} established nonmodularity for the full lattice of group topologies on a nonabelian free group. To distinguish the stated posets we locate lattice witnesses above one fixed Hausdorff topology.

\begin{theorem}\label{free}
For a free group $F$ of any rank at least two, the interval from its pro-$3$ topology to the discrete topology contains every finite lattice as a sublattice. Preservation of the endpoints of the ambient interval is not required. In particular $\HH(F)$ is not order-isomorphic to $\HH(A)$ for any abelian group $A$.
\end{theorem}
\begin{proof}
A base for the pro-$3$ topology $\rho$ consists of the normal kernels $U$ of maps to finite $3$-groups. It is directed by finite products. To see separation, use the power series substitution above over $\FF_3$. For a reduced word as above write $a_j=3^{d_j}b_j$, $3\nmid b_j$. The first positive degree term of $(1+X)^{a_j}$ is $b_j X^{3^{d_j}}$, also for negative exponents, by inversion and the Frobenius identity. The monomial with successive blocks $X_{i_j}^{3^{d_j}}$ has nonzero coefficient $\prod b_j$. Keep just the finitely many variables used and truncate above the degree of this monomial. The elements $1+I$ for the positive-degree ideal form a finite $3$-group, since $I$ is nilpotent and its cardinality is a power of three. Thus $\rho$ is Hausdorff in every rank.

Let $n\ge4$ be even, $B=\bigoplus_{i\in\ZZ}(S_n)_i$, and $Q=B\rtimes\langle t\rangle$ where $t$ shifts the coordinates by one. There is an epimorphism $q:F\to Q$ sending two generators to $t$ and $h=u_0v_1$, with $u=(1\,2)$ and $v=(2\,3\,\cdots\, n)$, and the others to the identity. Indeed $h^{n-1}=u_0$, $h^n=v_1$. Shifts give both permutations at every coordinate and conjugates of $u$ by powers of $v$ generate $S_n$. For every basic $U$ above, $Q/q(U)$ is a finite $3$-group. Each copy of $S_n$ is generated by involutions, so
\begin{equation}\label{eq-lift}
                         B\subseteq q(U).
\end{equation}

For $L\le S_n$ let $B_m(L)=\bigoplus_{|i|>m} L_i$ and define $T_L$ by the identity base
\[
                    U\cap q^{-1}(B_m(L)),\qquad m\ge0.
\]
These subgroups are directed downwards. For a fixed conjugating element in $Q$ the shift changes the cutoff by a bounded amount, and its base part has finite support and centralizes every sufficiently distant tail. Normality of $U$ gives the conjugation condition on $F$. This defines a group topology finer than $\rho$. By \eqref{eq-lift} the image of each displayed subgroup is exactly $B_m(L)$. Consequently $T_L\le T_K$ precisely when $K\le L$, as can be tested at an arbitrarily distant single coordinate.

We verify the two lattice identities
\begin{equation}\label{eq-ops}
             T_L\vee T_K=T_{L\cap K},\qquad
             T_L\wedge T_K=T_{\langle L,K\rangle}.
\end{equation}
The join follows by intersections of basic neighborhoods. For the meet, there is a fixed list of $r$ alternating factors from $L,K$ whose product is $\langle L,K\rangle$. Take a uniform length bound in the finite group and insert identities. Coordinatewise use of this list writes every element of $B_m(\langle L,K\rangle)$ as such a product of $r$ tail elements, choosing identity factors outside its finite support.

Let $\sigma$ be any common lower bound. Given a $\sigma$-neighborhood $O$ take $V$ with $V^{r+1}\subseteq O$. Then $V$ contains basic neighborhoods for both $T_L,T_K$, with a common $U,m$ by shrinking. For $x\in U\cap q^{-1}(B_m(\langle L,K\rangle))$, factor $q(x)$ as above. By \eqref{eq-lift} lift each factor into $U$ and thus into $V$. If $y$ is the product of the lifts, $y^{-1}x\in U\cap\ker q\subset V$. Hence $x\in O$, proving $\sigma\le T_{\langle L,K\rangle}$. The other inequality follows from order reversal. Both operations are computed in the full lattice and therefore agree with the operations in the indicated interval. In particular the top of this embedded dual subgroup lattice is $T_{\{1\}}$, which need not be discrete.

For an explicit failure of modularity take $n=4$ and
\[
 C=\langle(1\,2)\rangle,\quad
 X=\langle(1\,2),(3\,4)\rangle,\quad
 Y=\langle(2\,3\,4)\rangle .
\]
We have $C<X$, $X\cap Y=1$ and $\langle C,Y\rangle=S_4$. Therefore
\[
 T_X\vee(T_Y\wedge T_C)=T_X<T_C=(T_X\vee T_Y)\wedge T_C .
\]
More generally, by Pudl\'ak and T\r uma \cite{PT} the dual of any finite lattice embeds into a finite partition lattice. Adjoin singleton blocks to arrange an even $n\ge4$. The map taking a partition to the subgroup preserving each block setwise preserves meets by intersection and joins because edge transpositions of a connected graph generate its full symmetric group. Apply \eqref{eq-ops} to reverse the order again. All $n$ use the same $\rho$.

Finally every interval of Hausdorff topologies on an abelian group is modular. Indeed a meet has the base $U+V$ of sums of neighborhoods in the two topologies. Such sums define a group topology by commutativity, and every common lower bound is below it by shrinking neighborhoods before addition. For $\alpha\le\gamma$ consider a basic neighborhood $(U_\alpha\cap V_\eta)+W_\gamma$ of $(\alpha\vee\eta)\wedge\gamma$. Choose $U'_\alpha$ with $U'_\alpha-U'_\alpha\subset U_\alpha$ and $W'_\gamma\subset W_\gamma\cap U'_\alpha$. Then
\[
 U'_\alpha\cap(V_\eta+W'_\gamma)
 \ \subseteq\ (U_\alpha\cap V_\eta)+W_\gamma .
\]
This proves the required reverse modular inequality. Order isomorphisms preserve intervals and their meets and joins, proving the last assertion.
\end{proof}

\subsection{A finite factor invisible to the order}\label{invisible}
Questions 961 and 962 of \cite[Question 59, p.~403]{DS} ask whether either $\HH(G)$ or $\mathcal P(G)$ determines an infinite abelian group up to isomorphism. The example for distinct primes and the automatic continuity of the projection onto its finite factor already occur in an observation of D.~Remus, reported by Comfort \cite[Section 3J, p.~335]{Comfort} in connection with minimal almost periodicity. We spell out the consequence for both orders. Compare the coprime product argument in the proof of Theorem~1.1 and Remark~2.5 of the preprint version of \cite{Peng}.
\begin{proposition}
Let $A$ be abelian of finite exponent $m$ and let $B$ be finite abelian of exponent $n$ coprime to $m$. Restriction from $A\times B$ to $A$ gives order isomorphisms for both $\HH$ and $\mathcal P$.
\end{proposition}
\begin{proof}
Choose $r\equiv1\bmod m$, $r\equiv0\bmod n$. Multiplication by $r$ and $1-r$ are the two coordinate projections into their respective subgroups, continuous in every group topology. Their inverse pairing is addition, also continuous. Hausdorffness forces the finite factor to be discrete. Thus extension by the product with this finite discrete factor is the unique inverse, preserving inclusion. Precompactness passes to the continuous projection and back to the finite product, by finite covers by translates.
\end{proof}
With $A=\FF_2^{(\NN)}$ and $B=C_3$, the multipliers can be taken to be $3,4$ respectively. The two infinite groups have different exponents. Both reconstruction questions therefore have negative answers.

\section*{Declaration of AI use}
The authors used OpenAI Codex to assist in checking and verifying mathematical proofs, collecting relevant literature, and refining the language of the manuscript. The authors have independently reviewed and verified the mathematical arguments and references and take full responsibility for the accuracy, originality, and integrity of the manuscript.

\end{document}